\documentclass{article}
\PassOptionsToPackage{hyphens}{url}
\newif\ifemsstyle
\IfFileExists{ems-journal.sty}{\emsstyletrue}{\emsstylefalse}
\ifemsstyle
  \usepackage[lang=american,mode=submission]{ems-journal}
\else
  \usepackage[T1]{fontenc}
  \usepackage{lmodern,amsmath,amssymb,amsthm}
  \usepackage[a4paper,textwidth=132mm,textheight=204mm]{geometry}
  \usepackage{hyperref}
\fi
\usepackage{mathtools,mathrsfs,microtype}
\hypersetup{hidelinks,linktoc=all,
 pdftitle={Sharp bounds for the Bessel conjugate operator},
 pdfauthor={Rodrigo Banuelos, Adam Osekowski}}
\numberwithin{equation}{section}
\newtheorem{theorem}{Theorem}[section]
\newtheorem{lemma}[theorem]{Lemma}
\newtheorem{proposition}[theorem]{Proposition}
\newtheorem{corollary}[theorem]{Corollary}
\theoremstyle{definition}
\newtheorem{remark}[theorem]{Remark}

\newcommand{\R}{\mathbb R}
\newcommand{\C}{\mathbb C}
\newcommand{\dd}{\,\mathrm d}
\newcommand{\pv}{\operatorname{pv}}
\newcommand{\norm}[1]{\left\lVert#1\right\rVert}
\newcommand{\HH}{H}
\newcommand{\Bess}{\mathcal H}
\newcommand{\Hh}{\mathbb H}
\DeclareMathOperator{\sgn}{sgn}
\allowdisplaybreaks[2]

\begin{document}
\title{Sharp bounds for the Bessel conjugate operator}
\ifemsstyle
\titlemark{Sharp bounds for the Bessel conjugate operator}
\emsauthor{1}{\givenname{Rodrigo}\surname{Ba\~nuelos}}{R.~Ba\~nuelos}
%\emsauthor{2}{\givenname{Prabhu}\surname{Janakiraman}}{P.~Janakiraman}
\emsauthor{2}{\givenname{Adam}\surname{Os\k{e}kowski}}{A.~Os\k{e}kowski}

\Emsaffil{1}{
 \department{Department of Mathematics}
 \organisation{Purdue University}
 \address{150 N. University Street}
 \zip{47907}
 \city{West Lafayette, IN}
 \country{USA}
 \affemail{banuelos@purdue.edu}
}

\Emsaffil{2}{
 \department{Faculty of Mathematics, Informatics and Mechanics}
 \organisation{University of Warsaw}
 \address{Banacha 2, 02-097}
 \city{Warsaw}
 \country{Poland}
 \affemail{A.Osekowski@mimuw.edu.pl}
}
\else
\author{Rodrigo Ba\~nuelos \and Adam Os\k{e}kowski}
\date{}
\fi

\ifemsstyle\else\maketitle\fi
\begin{abstract}
We prove that for every $\lambda>0$ the $L^p$ norm of the Bessel
conjugate operator is the Pichorides constant $C_p$ when $p=2$ or
$p\ge3$. As $p\downarrow1$ the norm is asymptotic to
$2/(\pi(p-1))$ uniformly in $\lambda$. We adapt the Calder\'on--Zygmund method of rotations to
express the operator as a weighted average of one-dimensional Hilbert
transforms of even functions. The key to our analytic proof for
$p\ge3$ is a modification of the Bellman function constructed by
Os\k{e}kowski for Hilbert-space-valued orthogonal martingales.
\end{abstract}
\ifemsstyle
\keywords{Bessel conjugate operator, Bellman function, weighted Hilbert
transform, sharp inequalities, Riesz transforms}
\maketitle
\thispagestyle{plain}
\fi

\setcounter{tocdepth}{2}
\begingroup
\ifemsstyle\else
  \small
  \makeatletter
  \renewcommand*{\l@section}[2]{%
    \addvspace{.47em}%
    \begingroup\bfseries
    \@dottedtocline{1}{0em}{1.5em}{#1}{#2}%
    \endgroup}
  \makeatother
\fi
\tableofcontents
\endgroup
\ifemsstyle\else\clearpage\fi

\section{Introduction and statements of results}\label{sec:introduction}

For $1<p<\infty$, let $q=p/(p-1)$ and $p^*=\max\{p,q\}$.
By the theorem of Pichorides~\cite{Pichorides}, the Hilbert transform
\[
 \HH g(s)=\frac1\pi\pv\int_\R\frac{g(t)}{s-t}\dd t
\]
has norm $C_p=\cot(\pi/(2p^*))$ on $L^p(\R)$. We are interested in
the corresponding question for the Bessel conjugate operator.

The problem arises naturally in the study of the Riesz transforms
on $\R^n$, $n\ge2$. For $F\in C_0^\infty(\R^n)$ and $1\le j\le n$,
\[
 R_jF=-\partial_j(-\Delta)^{-1/2}F,\qquad
 \widehat{R_jF}(\xi)=-i\frac{\xi_j}{|\xi|}\widehat F(\xi)
 \quad(\xi\ne0).
\]
Iwaniec and Martin~\cite{IM} proved that each $R_j$ has norm $C_p$
on $L^p(\R^n)$. See also Ba\~nuelos and Wang~\cite{BW} for a
martingale proof. We write
\[
 \mathbf R=(R_1,\ldots,R_n)=-\nabla(-\Delta)^{-1/2},\qquad
 |\mathbf RF|=\left(\sum_{j=1}^n|R_jF|^2\right)^{1/2}.
\]
For a radial function $F(x)=f(|x|)$, the Laplacian acts on $f$ by
$\partial_r^2+(n-1)r^{-1}\partial_r$ and the gradient is radial.
Replacing $n-1$ by an arbitrary positive number $2\lambda$ leads
to the operators
\[
 L_\lambda=-\partial_r^2-\frac{2\lambda}{r}\partial_r,
 \qquad \Bess_\lambda=-\partial_r L_\lambda^{-1/2}
\]
on the half-line with measure $\dd\mu_\lambda(r)=r^{2\lambda}\dd r$.
We use the natural self-adjoint realization of $L_\lambda$ given by
the Hankel transform. See Subsection~\ref{an:spectral} for the
precise definition and \cite{BHNV} for background on Bessel operators.

Our first result gives the exact norm for a range of $p$ independent of $\lambda$.

\begin{theorem}\label{an:main}
For every $\lambda>0$ and every $p\in\{2\}\cup[3,\infty)$, the operator
$\Bess_\lambda$, initially defined on $L^2(\mu_\lambda)$, extends
boundedly to $L^p(\mu_\lambda)$ and
\[
 \boxed{\quad
 \norm{\Bess_\lambda}_{L^p(\mu_\lambda)\to L^p(\mu_\lambda)}
 =C_p.
 \quad}
\]
The norm is the same for real-valued and complex-valued functions.
The constant is sharp even for real-valued functions in
$C_0^\infty(0,\infty)$.
\end{theorem}

For $n\ge2$ and radial $F(x)=f(|x|)$, we have
\begin{equation}\label{intro:radial}
 \mathbf RF(x)=\frac{x}{|x|}\Bess_{(n-1)/2}f(|x|),\qquad
 \text{for a.e. }x\in\R^n.
\end{equation}
Thus $C_p$ is also the best constant in the inequality
$\|\,|\mathbf RF|\,\|_p\le C_p\|F\|_p$ for radial functions on
$\R^n$, $n\ge2$, when $p=2$ or $p\ge3$.

The method of rotations of Calder\'on and Zygmund~\cite{CZ}
expresses the Riesz transforms in terms of Hilbert transforms
along lines. If $|\theta|=1$, $y\perp\theta$ and $|y|=b$, the
restriction of $F$ to the line $y+s\theta$ is the even function
\[
 g_b(s)=F(y+s\theta)=f(\sqrt{s^2+b^2}).
\]
For $s>0$ the substitution $r=\sqrt{s^2+b^2}$ gives
\[
 \dd r=w_b(s)\dd s,\qquad
 w_b(s)=\frac{|s|}{\sqrt{s^2+b^2}},\qquad b\ge0,
\]
with $w_0=1$ almost everywhere. The following inequality is the
main step in the proof of Theorem~\ref{an:main}.

\begin{theorem}\label{an:weighted}
Let $p\ge3$ and $b\ge0$. For every even real-valued function
$g\in C_0^\infty(\R)$,
\begin{equation}\label{an:weighted-H-bound}
 \int_\R |\HH g(s)|^p w_b(s)\dd s
 \le C_p^p\int_\R |g(s)|^p w_b(s)\dd s.
\end{equation}
\end{theorem}

A locally integrable function $w>0$ almost everywhere belongs to
the Muckenhoupt class $A_p(\R^n)$ if
\[
 [w]_{A_p}=\sup_Q
 \left(\frac1{|Q|}\int_Q w(x)\dd x\right)
 \left(\frac1{|Q|}\int_Q w(x)^{-1/(p-1)}\dd x\right)^{p-1}<\infty ,
\]
where $Q$ ranges over cubes with sides parallel to the coordinate
axes. For $b>0$ we have $w_b\in A_p(\R)$ precisely when $p>2$,
since $w_b(s)$ is comparable to $\min\{1,|s|/b\}$. Thus, by the classical theorem
of Hunt, Muckenhoupt and Wheeden~\cite{HMW}, $\HH$ is bounded
on $L^p(w_b\,\dd s)$ precisely in this range. See also
Petermichl~\cite{Petermichl} and Hyt\"onen~\cite{Hytonen}
for the sharp dependence of the weighted norm estimates
on the $A_p$ characteristic.

What is perhaps surprising in Theorem~\ref{an:weighted} is that,
for $p\ge3$, the norm of $\HH$ on even functions in
$L^p(w_b\,\dd s)$ is exactly the Pichorides constant $C_p$,
just as in the unweighted case. The same is true for odd
functions. For $b>0$, however, the norm on the full space
is strictly larger than $C_p$. See Proposition~\ref{w:transfer}
and Theorem~\ref{w:strict}.

For $b>0$, the restriction $p\ge3$ in Theorem~\ref{an:weighted}
is sharp. By Proposition~\ref{prop:slice-sharp}, the norm of $\HH$
on even functions in $L^p(w_b\,\dd s)$ is $\tan(\pi/p)>C_p$ for
$2<p<3$. For $1<p\le2$ this restriction of $\HH$ is unbounded.
The Bessel conjugate operator, however, is an isometry on
$L^2(\mu_\lambda)$.

Write $d=2\lambda+1$ and $\|\cdot\|_{p\to p}$ for the operator norm on
$L^p(\mu_\lambda)$. For $2<s\le3$ put
\[
 \mathcal A(s)=C_s\,\Gamma\left(\frac{s-1}{2}\right)^{1/s}
 \Gamma\left(\frac12+\frac1{s-1}\right)^{1-1/s}.
\]

\begin{theorem}\label{thm:remaining}
For every $\lambda>0$ and $1<p<3$,
\begin{equation}\label{eq:remaining}
 C_p\le\|\Bess_\lambda\|_{p\to p}\le
 \begin{cases}
  7+2(q-8)/\pi,&1<p\le8/7,\\[2pt]
  7^{\frac43(2/p-1)},&8/7\le p\le2,\\[2pt]
  \displaystyle\inf_{p\le s\le3}\mathcal A(s)^{(1-2/p)/(1-2/s)},&2<p<3.
 \end{cases}
\end{equation}
In particular, uniformly in $\lambda>0$,
\begin{equation}\label{eq:sharp-limit}
 \lim_{p\downarrow1}(p-1)\|\Bess_\lambda\|_{p\to p}=\frac2\pi.
\end{equation}
\end{theorem}

For $2<p<3$, taking $s=3$ in \eqref{eq:remaining} gives
$3^{3/2-3/p}$, the bound obtained by interpolation between
the sharp estimates at $p=2$ and $p=3$. In
Section~\ref{sec:remaining} we determine the minimizing
value of $s$ and obtain explicit estimates for
$\mathcal A(s)$ which yield the following improvement.

\begin{corollary}\label{cor:below-three}
For every $\lambda>0$ and $2<p<3$,
\[
 \|\Bess_\lambda\|_{p\to p}\le
 \begin{cases}
 (5.16)^{1-2/p}, & 2<p\le23/8,\\[4pt]
 C_p\exp\bigl((3-p)^2/8\bigr), & 23/8<p<3.
 \end{cases}
\]
Both estimates strictly improve the interpolation bound
$3^{3/2-3/p}$ and exceed the Pichorides constant $C_p$
by less than $0.9\%$.
\end{corollary}

Observe also that as $p\uparrow3$ the difference between
our upper bound and $C_p$ is $O((3-p)^2)$, while
$3^{3/2-3/p}-C_p$ vanishes only to first order.

We conjecture that the norm of $\Bess_\lambda$ is $C_p$ for
every $\lambda>0$ and $1<p<\infty$.

\subsection{Outline of the proofs}

For $k=2\lambda>0$ and $f\in C_0^\infty(0,\infty)$ we prove that
\[
 \Bess_\lambda f(r)=\frac{k}{r^k}\int_0^r
 b^{k-1}(\HH g_b)(\sqrt{r^2-b^2})\dd b.
\]
For $k=n-1$ this is the radial form of the method of rotations.
Since $kr^{-k}b^{k-1}\dd b$ is a probability measure on $(0,r)$,
Jensen's inequality and integration in $r$ reduce the case $p\ge3$
to Theorem~\ref{an:weighted}. At two we use the Hankel isometry.

To prove Theorem~\ref{an:weighted} we modify the Bellman function
constructed by Os\k{e}kowski for orthogonal martingales
\cite[Section~4.3]{Osekowski}. We retain its harmonic branch,
which also appears in Ba\~nuelos and Wang~\cite{BW}, and extend
it to a superharmonic function $U_p$ on $\C$ satisfying
\[
 U_p(x+iy)\ge |y|^p-C_p^p|x|^p,\qquad U_p(x)\ge0
 \quad (x,y\in\R).
\]
Let $F$ be the analytic extension of $g+i\HH g$ to the upper half-plane.
Since $g$ is even and real-valued, $F$ takes real values on the
positive imaginary axis. Thus $G_b(\zeta)=F(\sqrt{\zeta-b}\sqrt{\zeta+b})$
is real-valued on $(-b,b)$.
The second inequality allows us to discard this interval in
$\int_\R U_p(G_b)\le0$. A change of variables on the two remaining
intervals gives \eqref{an:weighted-H-bound}.

In logarithmic coordinates the singular part $1/(\pi x)$ gives the
lower bound by localization. Near $p=1$ we match the slowly decaying
terms by dilates of the logarithmic kernel of the Hilbert transform
on even functions. Their coefficients sum to at most one and the error
is uniformly bounded in $L^1$, giving \eqref{eq:sharp-limit}.
For $2<p<3$ we use rotations with the weight $w_b^{p-2}$.

\subsection{Organization of the paper}

Section~\ref{sec:weighted} proves Theorem~\ref{an:weighted} and
determines the best constants for even and odd functions.
Section~\ref{sec:rotations} derives the rotation formula and the
logarithmic kernel, proves Theorem~\ref{an:main} and treats radial
functions. Section~\ref{sec:remaining} proves Theorem~\ref{thm:remaining}
and Corollary~\ref{cor:below-three}. Section~\ref{sec:mart} outlines
a martingale proof based on the Cotlar method given in \cite{CotlarMartingales} and compares the  bounds with the constants of
Davis and Os\k{e}kowski. In Section~\ref{sec:weighted-riesz} we consider the
weight $w_b(x_j)$ on $\R^n$. For $p\ge3$ and $b>0$ we obtain the
sharp bound $C_p$ for the full Riesz vector on radial functions.
For the same weight we show that this bound fails for $R_j$ even
on functions symmetric about the $x_j$-axis.

\ifemsstyle\else\clearpage\fi
\section{The superharmonic function and the weighted Hilbert transform inequality}
\label{sec:weighted}

\subsection{Construction of the superharmonic function}
\label{an:sec-majorant}

Fix $p\ge3$ and write
\begin{equation}\label{an:constants}
 \alpha=\frac{\pi}{2p},\qquad C_p=\cot\alpha,
 \qquad K_p=\frac{\cos^{p-1}\alpha}{\sin\alpha}.
\end{equation}
In polar coordinates the construction reduces to a comparison
of two functions of the angle. The first step is valid for
every $p>2$.

\begin{lemma}\label{an:angular}
For $p>2$, let $\alpha,C_p,K_p$ be given by \eqref{an:constants}, and set
\[
 V(\theta)=\cos^p\theta-C_p^p\sin^p\theta,
 \qquad 0\le\theta\le\frac{\pi}{2}.
\]
Then
\begin{equation}\label{an:angular-bounds}
 V(\theta)\le K_p\cos(p\theta)
 \quad\left(0\le\theta\le\frac{\pi}{2}\right),
 \qquad V(\theta)\le-K_p\quad(2\alpha\le\theta\le\pi/2).
\end{equation}
\end{lemma}

\begin{proof}
The function $V$ is strictly decreasing in the open interval, and
\[
 V(\alpha)=0,\qquad V'(\alpha)=-pK_p,
 \qquad V'(0)=0.
\]
Direct differentiation gives
\[
 F(\theta):=V''(\theta)+p^2V(\theta)
 =p(p-1)\bigl(\cos^{p-2}\theta-C_p^p\sin^{p-2}\theta\bigr).
\]
Thus $F$ changes sign once, from positive to negative, at
\[
 \theta_* =\arctan\bigl(C_p^{-p/(p-2)}\bigr)<\alpha.
\]
On $[0,\alpha]$ introduce
\[
 W(\theta)=V'(\theta)\cos(p\theta)+pV(\theta)\sin(p\theta).
\]
We have $W'=F\cos(p\theta)$ and $W(0)=W(\alpha)=0$.
Consequently $W$ first increases and then decreases, so $W\ge0$ there.
It follows that $V(\theta)/\cos(p\theta)$ is nondecreasing on
$[0,\alpha)$, with limit
\[
 \lim_{\theta\uparrow\alpha}\frac{V(\theta)}{\cos(p\theta)}
 =\frac{V'(\alpha)}{-p}=K_p.
\]
This proves the first inequality on $[0,\alpha]$.

On $[\alpha,2\alpha]$, put $D(\theta)=K_p\cos(p\theta)-V(\theta)$.
Its initial data at $\alpha$ vanish and $D''+p^2D=-F\ge0$.
The elementary solution formula therefore gives
\[
 D(\theta)=\frac1p\int_\alpha^\theta
 \sin\bigl(p(\theta-v)\bigr)(-F(v))\dd v\ge0,
\]
since $0\le p(\theta-v)\le\pi/2$ throughout this integral.
In particular $V(2\alpha)\le K_p\cos\pi=-K_p$.
Monotonicity of $V$ now gives, for $\theta\ge2\alpha$,
\[
 V(\theta)\le-K_p\le K_p\cos(p\theta).
\]
Both assertions follow.
\end{proof}

We now extend the harmonic branch from the cone $|y|\ge C_p|x|$.
The condition $p\ge3$ enters when we check the sign of the
extension on the real axis.

\begin{proposition}\label{an:majorant}
For every $p\ge3$ there is a continuous superharmonic function
$U_p:\C\to\R$, homogeneous of degree $p$, such that
\begin{align}
 U_p(x+iy)&\ge |y|^p-C_p^p|x|^p,\label{an:majorizes}\\
 U_p(x)&\ge0\qquad(x\in\R),\label{an:real-positive}\\
 |U_p(z)|&\le K_p|z|^p.\label{an:growth}
\end{align}
\end{proposition}

\begin{proof}
For $z=x+iy\ne0$, use the coordinates
\[
 \rho=|z|,\qquad |x|=\rho\sin\theta,
 \qquad |y|=\rho\cos\theta,
 \qquad 0\le\theta\le\frac\pi2.
\]
Define $U_p(0)=0$ and $U_p(z)=\rho^p\Phi_p(\theta)$.
For $3\le p\le4$, take
\begin{equation}\label{an:phi-small}
 \Phi_p(\theta)=K_p\cos(p\theta).
\end{equation}
For $p\ge4$, put $\theta_0=\pi/2-2\alpha$ and take
\begin{equation}\label{an:phi-large}
 \Phi_p(\theta)=
 \begin{cases}
 K_p\cos(p\theta),&0\le\theta\le2\alpha,\\
 -K_p,&2\alpha\le\theta\le\theta_0,\\
 K_p\cos\bigl(p(\pi/2-\theta)\bigr),
       &\theta_0\le\theta\le\pi/2.
 \end{cases}
\end{equation}
Here $\theta_0\ge2\alpha$. At $p=4$ the middle interval consists of
one point, and the two definitions coincide.

Continuity, homogeneity and \eqref{an:growth} follow from these formulas.
Lemma~\ref{an:angular} proves \eqref{an:majorizes} directly for
$3\le p\le4$. For $p\ge4$, it proves the assertion on
$[0,2\alpha]$. On the remaining interval it gives
$V\le-K_p\le\Phi_p$, as required.
For $3\le p\le4$,
\[
 \Phi_p(\pi/2)=K_p\cos(p\pi/2)\ge0,
 \qquad \Phi_p'(\pi/2)=-pK_p\sin(p\pi/2)\ge0.
\]
For $p\ge4$, $\Phi_p(\pi/2)=K_p$ and $\Phi_p'(\pi/2)=0$.
This proves \eqref{an:real-positive}, including its zero value at $p=3$.

It remains to check superharmonicity, including all interfaces.
Away from the axes and joining rays, the polar-coordinate formula gives
\begin{equation}\label{an:polar-laplacian}
 \Delta U_p=\rho^{p-2}(\Phi_p''+p^2\Phi_p).
\end{equation}
The expression in parentheses is zero on each cosine piece and equals
$-p^2K_p$ on the constant piece. At the two joining angles in
\eqref{an:phi-large}, the values and first derivatives agree, so there
are no distributional terms supported on those rays.
Reflection across the imaginary axis introduces no term either, since
$\Phi_p'(0)=0$.
Across the real axis, the jump of the normal derivative is
\[
 \partial_yU_p(x,0+)-\partial_yU_p(x,0-)
 =-2|x|^{p-1}\Phi_p'(\pi/2)\le0\qquad(x\ne0).
\]
Thus the measure contribution on that axis is nonpositive.
Finally, $U_p=O(\rho^p)$ and its one-sided gradients are
$O(\rho^{p-1})$ near the origin. Integration by parts outside a circle
of radius $\varepsilon$ produces boundary terms of orders
$O(\varepsilon^p)$ and $O(\varepsilon^{p+1})$ against any fixed smooth
test function. Both vanish as $\varepsilon\downarrow0$.
There is therefore no additional distribution supported at the origin.
We have proved $\Delta U_p\le0$ in the sense of distributions on $\C$.
Since $U_p$ is continuous, it is superharmonic.
\end{proof}

\begin{remark}\label{an:osekowski-comparison}
On the cone $|y|\ge C_p|x|$, the function above agrees with the
harmonic branch of the special function in
\cite[Section~4.3]{Osekowski}. Outside that cone the function in that reference equals
$|y|^p-C_p^p|x|^p$, and hence is negative on the nonzero real axis.
The continuation \eqref{an:phi-small}--\eqref{an:phi-large} supplies
the nonnegative real-axis values needed below.
\end{remark}

\subsection{A boundary integral inequality}
\label{an:sec-weighted-hilbert}

Write $\Hh=\{z\in\C:\operatorname{Im}z>0\}$.
The next elementary boundary principle replaces any need to normalize
the analytic function at an interior point.

\begin{lemma}\label{an:boundary-principle}
Let $p>1$, and let $U$ be a continuous superharmonic function on $\C$
with $|U(z)|\le A|z|^p$. Suppose that $G$ is bounded and holomorphic
on $\Hh$, continuous on its closure, and satisfies
$G(z)=O(|z|^{-1})$ as $|z|\to\infty$ in the closed half-plane.
Then $U\circ G$ has integrable boundary values and
\begin{equation}\label{an:boundary-integral}
 \int_\R U(G(v))\dd v\le0.
\end{equation}
\end{lemma}

\begin{proof}
The function $W=U\circ G$ is bounded, continuous and superharmonic.
Indeed, regularizing $U$ by smooth convolution gives
$\Delta(U_\varepsilon\circ G)=|G'|^2(\Delta U_\varepsilon)\circ G\le0$.
Local uniform convergence gives the assertion for $U$ itself.
Its boundary values satisfy $W(v)=O(|v|^{-p})$ and hence belong to
$L^1(\R)$. Let $P[W]$ be their Poisson extension.
The bounded-half-plane minimum principle applied to $W-P[W]$ gives
\[
 \frac1\pi\int_\R\frac{h}{h^2+v^2}W(v)\dd v\le W(ih)
 \qquad(h>0).
\]
For completeness, on a half-disc of radius $R>h$ the difference
$W-P[W]$ has zero values on the diameter and a uniform lower bound
$-M$ on the semicircle. The harmonic barrier
\[
 \omega_R(z)=\frac2\pi\arg\frac{R+z}{R-z}
\]
equals zero on the diameter and one on the semicircle. The minimum
principle gives $(W-P[W])(ih)\ge-M\omega_R(ih)$, while
$\omega_R(ih)=(4/\pi)\arctan(h/R)\to0$. This proves the comparison.
Multiplying the displayed inequality by $\pi h$ gives
\[
 \int_\R\frac{h^2}{h^2+v^2}W(v)\dd v
 \le\pi hW(ih)=O(h^{1-p}).
\]
Dominated convergence on the left and $p>1$ on the right prove
\eqref{an:boundary-integral}.
\end{proof}

\subsection[Proof of Theorem~\ref*{an:weighted}]
  {Proof of Theorem~\ref{an:weighted}}\label{sec:proof-weighted}

Fix $p\ge3$ and $b\ge0$. For an even real-valued function
$g\in C_0^\infty(\R)$, consider the analytic function
\[
 F(z)=\frac{i}{\pi}\int_\R\frac{g(s)}{z-s}\dd s,
 \qquad z\in\Hh.
\]
It extends continuously to the real line with values $g+i\HH g$.
Both $g$ and $\HH g$ are bounded, and their Poisson extensions are
the real and imaginary parts of $F$, so $F$ is bounded on $\Hh$.
Compact support also gives $F(z)=O(|z|^{-1})$ at infinity, uniformly
in the closed half-plane. Writing $P_tg$ for the ordinary Poisson
extension at height $t>0$, we obtain by evenness
\begin{equation*}
 F(it)=P_tg(0)=\frac1\pi\int_\R\frac{t g(s)}{s^2+t^2}\dd s\in\R.
\end{equation*}

Use the principal square roots to define
\[
 Z_b(\zeta)=\sqrt{\zeta-b}\sqrt{\zeta+b},\qquad
 G_b(\zeta)=F(Z_b(\zeta)).
\]
The map $Z_b$ is holomorphic on $\Hh$, takes its values in $\Hh$,
and is asymptotic to $\zeta$ at infinity. It extends continuously
to the boundary, where
\[
 Z_b(v)=
 \begin{cases}
 \operatorname{sgn}(v)\sqrt{v^2-b^2},&|v|\ge b,\\
 i\sqrt{b^2-v^2},&|v|<b.
 \end{cases}
\]
Thus $G_b$ satisfies Lemma~\ref{an:boundary-principle}.
Apply that lemma to the majorant of Proposition~\ref{an:majorant}.
For $|v|<b$, $G_b(v)\in\R$, so \eqref{an:real-positive} gives
\[
 \int_{|v|>b}U_p(G_b(v))\dd v
 \le\int_\R U_p(G_b(v))\dd v\le0.
\]
On the two exterior intervals make the substitution
\[
 s=\operatorname{sgn}(v)\sqrt{v^2-b^2},\qquad
 v=\operatorname{sgn}(s)\sqrt{s^2+b^2},\qquad
 \dd v=w_b(s)\dd s.
\]
It follows that
\[
 \int_\R U_p(g(s)+i\HH g(s))w_b(s)\dd s\le0.
\]
All integrals here are absolutely convergent by \eqref{an:growth}
and the decay of $F$ at infinity. Applying \eqref{an:majorizes}
gives \eqref{an:weighted-H-bound} and completes the proof of
Theorem~\ref{an:weighted}.

\subsection[The range of exponents in Theorem~\ref*{an:weighted}]
  {The range of exponents in Theorem~\ref{an:weighted}}

The next result explains why estimating each $\HH g_b$ separately
cannot give the Pichorides bound below three. We use the estimate
for odd functions in Subsection~\ref{sec:weighted-rotations}.
For related weighted inequalities see Andersen~\cite{Andersen} and
Gilles and Meskhi~\cite{GM}.

\begin{proposition}\label{prop:slice-sharp}
For $b>0$ let $W_{p,b}$ denote the norm of $\HH$ on
$L^p(w_b\,\dd s)$ restricted to even real-valued functions in
$C_0^\infty(\R)$. Then
\[
 W_{p,b}=
 \begin{cases}
  \infty,&1<p\le2,\\
  \tan(\pi/p),&2<p<3,\\
  C_p,&3\le p<\infty.
 \end{cases}
\]
For odd functions the best constant is $C_p$ for every $1<p<\infty$.
\end{proposition}

\begin{proof}
For both even and odd functions the best constant is at least $C_p$.
For a real-valued function $f\in C_0^\infty(\R)$ take
$g_L(s)=f(s-L)\pm f(-s-L)$. On each translate of $[-M,M]$ by $\pm L$
the weight tends uniformly to one and the contribution to $\HH g_L$
from the other translate tends uniformly to zero as $L\to\infty$.
Integrating on these two intervals and letting first $L$ and then
$M$ tend to infinity gives the unweighted inequality for $f$ with
the same constant. This proves sharpness in Theorem~\ref{an:weighted}.

Suppose $1<p<3$ and $W_{p,b}<\infty$. Apply the bound to
$g(\cdot/\varepsilon)$ and change variables. Multiplying both sides
of the integral inequality by $b/\varepsilon^2$ gives the weight
$b|s|/\sqrt{b^2+\varepsilon^2s^2}$. Monotone convergence as
$\varepsilon\downarrow0$ gives the same bound with weight $|s|$.
For $1<p\le2$ this is impossible, since a nonnegative nonzero even test
function has $\HH g(s)\sim(\int g)/(\pi s)$ at infinity.

Let $2<p<3$ and $a=2/p$. Choose a smooth cutoff $0\le\chi\le1$
which vanishes on $[0,1/2]$ and equals one on $[1,\infty)$. Put
$g_R(s)=|s|^{-a}\chi(|s|)\chi(R/|s|)$, with $g_R(0)=0$.
Its $p$th power has integral $2\log R+O(1)$ against $|s|\dd s$.
For $s=R^u$, $0<u<1$, pairing the two half-lines gives
\[
 s^a\HH g_R(s)=\frac2\pi\pv\int_0^\infty
 \frac{t^{-a}\chi(st)\chi(R/(st))}{1-t^2}\dd t
 \longrightarrow\frac2\pi\pv\int_0^\infty
 \frac{t^{-a}}{1-t^2}\dd t=\tan\frac{\pi}{p}.
\]
The cutoffs equal one near $t=1$ for large $R$, and both tails
are integrable. The last equality follows by putting $v=t^2$
and using the reflection formula for the digamma function.
Integrating over $1<s<R$ and using $\dd s/s=(\log R)\dd u$,
oddness and Fatou's lemma give $W_{p,b}\ge\tan(\pi/p)$.

For the reverse inequality put $\beta=\pi/p$, $c=\tan\beta$,
$A=\sin^{p-1}\beta/\cos\beta$, and define
\[
 U(x+iy)=-A\,\operatorname{Im}\bigl((|x|+i|y|)^p\bigr).
\]
We use the principal branch. The function is harmonic in each open quadrant and vanishes on
the real axis. The jumps of its normal derivatives across the real
and imaginary axes are, respectively,
\[
 -2pA|x|^{p-1},\qquad
 -2pA\sin\bigl((p-1)\pi/2\bigr)|y|^{p-1}.
\]
Both are nonpositive. Homogeneity excludes an atom at the origin,
so $U$ is superharmonic. To see that $U(x+iy)\ge |y|^p-c^p|x|^p$,
put $F(t)=t^p+A\operatorname{Im}((1+it)^p)$. For $t>0$,
\[
 \frac{F'(t)}{pt^{p-1}}
 =1+A\operatorname{Re}\bigl((t^{-1}+i)^{p-1}\bigr).
\]
The right side vanishes at $t=c$ and decreases strictly, since
$\operatorname{Re}((s+i)^{p-2})>0$ for $s>0$. Hence
$F(t)\le F(c)=c^p$. Homogeneity and continuity give the desired
majorization. Since $U$ vanishes on the real axis and $|U(z)|\le
A|z|^p$, we may apply Lemma~\ref{an:boundary-principle} to $U$ and
$G_b$ as in Subsection~\ref{sec:proof-weighted}. The same change
of variables yields $W_{p,b}\le c$.

Finally, if $g$ is odd, put $h(y)=\sgn(y)g(\sqrt{y^2-b^2})$
for $|y|>b$ and zero elsewhere. Pairing the two half-lines and
setting $u^2=s^2+b^2$ gives, for $x>0$,
\[
 (\HH h)(\sqrt{x^2+b^2})
 =\frac2\pi\pv\int_b^\infty\frac{u h(u)}{x^2+b^2-u^2}\dd u
 =\HH g(x).
\]
Since $\HH g$ and $\HH h$ are even, Pichorides' theorem gives
\[
 \int_\R |\HH g|^p w_b\dd s
 =\int_{|y|>b}|\HH h(y)|^p\dd y
 \le C_p^p\int_\R |h(y)|^p\dd y
 =C_p^p\int_\R |g|^p w_b\dd s .
\]
\end{proof}

\section{The method of rotations and the Bessel conjugate operator}
\label{sec:rotations}

\subsection{The Bessel operator and its conjugate kernel}\label{an:spectral}
Put $k=2\lambda>0$ and $\nu=(k-1)/2$. Let
\[
 (\mathscr H_\nu f)(s)
 =\int_0^\infty f(r)(rs)^{-\nu}J_\nu(rs)r^{2\nu+1}\dd r
\]
be the unitary, self-inverse Hankel transform on
$L^2((0,\infty),r^{2\nu+1}\dd r)$. Define
$L_\lambda=\mathscr H_\nu(s^2\mathscr H_\nu)$ and
$P_t^\lambda=\mathscr H_\nu(e^{-ts}\mathscr H_\nu)$.
This realization imposes no zero trace at the origin when $0<\lambda<1/2$.

The identity $(z^{-\nu}J_\nu(z))'=-z^{-\nu}J_{\nu+1}(z)$ gives,
initially for spectral cutoffs,
\begin{equation}\label{an:hankel-riesz}
 \Bess_\lambda f(r)
 =r\,\mathscr H_{\nu+1}
       \bigl(s^{-1}\mathscr H_\nu f(s)\bigr)(r).
\end{equation}
The two Hankel isometries consequently give
\begin{equation}\label{an:isometry}
 \norm{\Bess_\lambda f}_{L^2(\mu_\lambda)}^2
 =\int_0^\infty
   |s^{-1}\mathscr H_\nu f(s)|^2s^{2\nu+3}\dd s
 =\norm f_{L^2(\mu_\lambda)}^2.
\end{equation}
By Weber's exponential integral \cite[Eq.~10.22.67]{DLMF}, the
Hankel representation gives the heat kernel relative to $\mu_\lambda$,
\[
 W_v^\lambda(r,\rho)
 =\frac{(r\rho)^{-\nu}}{2v}
 e^{-(r^2+\rho^2)/(4v)}
 I_\nu\!\left(\frac{r\rho}{2v}\right).
\]
We use the integral representation \cite[Eq.~10.32.2]{DLMF}
\[
 I_\nu(z)=\frac{(z/2)^\nu}{\sqrt\pi\,\Gamma(\nu+1/2)}
 \int_{-1}^1 e^{zq}(1-q^2)^{\nu-1/2}\dd q,
 \qquad \nu>-\tfrac12.
\]
Substitution in the subordination formula
\[
 P_t^\lambda=\frac{t}{2\sqrt\pi}\int_0^\infty
       e^{-t^2/(4v)}e^{-vL_\lambda}\frac{\dd v}{v^{3/2}},\qquad t>0,
\]
and evaluation of the gamma integral give
\begin{equation}\label{an:poisson-kernel}
 P_t^\lambda(r,\rho)=\frac{k}{\pi}\int_{-1}^1
 \frac{t(1-q^2)^{(k-2)/2}}
 {(r^2+\rho^2-2r\rho q+t^2)^{(k+2)/2}}\dd q.
\end{equation}
Indeed, the coefficient is
$2\Gamma((k+2)/2)/(\pi\Gamma(k/2))=k/\pi$.

For $f\in C_0^\infty(0,\infty)$, integration in the height followed
by differentiation in $r$ gives
\begin{align}
 \Bess_\lambda P_t^\lambda f(r)
 &=\int_0^\infty Q_t^\lambda(r,\rho)f(\rho)\rho^k\dd\rho,
 \label{an:conjugate-integral}\\
 Q_t^\lambda(r,\rho)
 &=\frac{k}{\pi}\int_{-1}^1
 \frac{(r-\rho q)(1-q^2)^{(k-2)/2}}
 {(r^2+\rho^2-2r\rho q+t^2)^{(k+2)/2}}\dd q.
 \label{an:conjugate-kernel}
\end{align}
Indeed, for $T>t$ spectral calculus gives
\[
 -\partial_r\int_t^T P_s^\lambda f\dd s
 =\Bess_\lambda(P_t^\lambda-P_T^\lambda)f.
\]
As $T\to\infty$, the right side converges in $L^2$ by
\eqref{an:isometry}. The differentiated integrals on the left
converge locally uniformly since $t,k>0$ and $f$ has compact support.

\subsection{The averaging formula}\label{an:bessel}

The parameter $b$ represents the distance of a line from the origin
in the Euclidean case.

\begin{proposition}\label{an:average}
For $f\in C_0^\infty(0,\infty)$, extend $f$ by zero at the origin.
For $b\ge0$, put $g_b(s)=f(\sqrt{s^2+b^2})$. Then
\begin{equation}\label{an:average-formula}
 \Bess_\lambda f(r)=\frac{k}{r^k}
 \int_0^r b^{k-1}(\HH g_b)(\sqrt{r^2-b^2})\dd b,
 \qquad r>0.
\end{equation}
The right side is a continuous representative of the spectral
transform of $f$.
\end{proposition}
\begin{proof}
In \eqref{an:conjugate-integral} change from $(\rho,q)$ to $(a,\eta)$ by
\[
 z=\rho q=r-a\eta,\qquad h=\rho\sqrt{1-q^2}=a\sqrt{1-\eta^2}.
\]
Both pairs parametrize the upper half-plane $h>0$ with $a,\rho>0$
and $-1<q,\eta<1$. Thus $a^2=r^2+\rho^2-2r\rho q$ and
$\rho^2=r^2+a^2-2ra\eta$. Computing $h^{k-1}\dd z\dd h$ in both
coordinates gives
\begin{equation}\label{an:jacobian}
 \rho^k(1-q^2)^{(k-2)/2}\dd\rho\dd q
 =a^k(1-\eta^2)^{(k-2)/2}\dd a\dd\eta.
\end{equation}
Pairing positive and negative values of $\eta$ therefore gives
\begin{align*}
 \Bess_\lambda P_t^\lambda f(r)
 &=\frac{k}{\pi}\int_0^1\eta(1-\eta^2)^{(k-2)/2}
 \int_0^\infty\frac{a^{k+1}D_f(r,a,\eta)}{(a^2+t^2)^{(k+2)/2}}
 \dd a\dd\eta,\\
 D_f(r,a,\eta)
 &=f(\sqrt{r^2+a^2-2ra\eta})-f(\sqrt{r^2+a^2+2ra\eta}).
\end{align*}
Locally uniformly in $r$, $D_f=O(a)$ as $a\downarrow0$ and $D_f=0$
for large $a$, uniformly in $\eta$. The factor multiplying $D_f$
in the inner integral is at most $1/a$. Since $k>0$, dominated
convergence as $t\downarrow0$ gives a continuous limit with this
factor replaced by $1/a$. Strong $L^2$ convergence identifies the
limit with $\Bess_\lambda f$ almost everywhere.

Set $b=r\sqrt{1-\eta^2}$ and $s=r\eta$. Then
$D_f=g_b(s-a)-g_b(s+a)$, whose integral against $\dd a/(\pi a)$
is $\HH g_b(s)$. Since $-\eta(1-\eta^2)^{(k-2)/2}\dd\eta
=r^{-k}b^{k-1}\dd b$, this proves \eqref{an:average-formula}.
\end{proof}

\subsection[Proof of the upper bound in Theorem~\ref*{an:main}]
  {Proof of the upper bound in Theorem~\ref{an:main}}\label{an:upper-section}
For $r>0$ let $\dd\nu_r(b)=kr^{-k}b^{k-1}\dd b$ on $(0,r)$.
Let $f\in C_0^\infty(0,\infty)$ be real-valued. For $p\ge3$, Jensen's
inequality for $\nu_r$, Tonelli's theorem and Theorem~\ref{an:weighted} give
\begin{align}
 \norm{\Bess_\lambda f}_{L^p(\mu_\lambda)}^p
 &\le k\int_0^\infty b^{k-1}\int_b^\infty
 |\HH g_b(\sqrt{r^2-b^2})|^p\dd r\dd b\notag\\
 &=\frac{k}{2}\int_0^\infty b^{k-1}
 \int_\R|\HH g_b(s)|^p
       w_b(s)\dd s\dd b\notag\\
 &\le C_p^p\frac{k}{2}\int_0^\infty b^{k-1}
 \int_\R|g_b(s)|^p
       w_b(s)\dd s\dd b\notag\\
 &=C_p^p\int_0^\infty |f(r)|^p r^k\dd r.
 \label{an:upper}
\end{align}
Here $\dd r=w_b(s)\dd s$ for $s>0$ and both absolute values are even.
Reversing the substitution gives the last equality. Simultaneous
$L^2$ and $L^p$ approximation identifies the extension with the
spectral operator on the intersection. Together with \eqref{an:isometry}
this proves the upper bound in Theorem~\ref{an:main}.

\begin{remark}\label{an:complex}
For a complex-valued function $f$, apply the inequality to
$\operatorname{Re}(e^{i\theta}f)$ and average over $0<\theta<2\pi$.
Since $\Bess_\lambda$ commutes with taking real parts, both integrals
acquire the same factor $(2\pi)^{-1}\int_0^{2\pi}|\cos\theta|^p\dd\theta$.
Thus the constant is unchanged.
\end{remark}

At $p=2$, Proposition~\ref{prop:slice-sharp} gives no finite bound
for the individual Hilbert transforms with $b>0$, yet the average
in \eqref{an:average-formula} is an isometry. All the
functions $g_b$ come from the same $f$. To see exactly what
Jensen's inequality discards, let
$h_b(r)=\HH g_b(\sqrt{r^2-b^2})$ and
$\dd\Pi_\lambda(r,b)=\dd\nu_r(b)\dd\mu_\lambda(r)$. Then
\[
 \iint |h_b(r)|^2\dd\Pi_\lambda-\|f\|_{L^2(\mu_\lambda)}^2
 =\iint |h_b(r)-\Bess_\lambda f(r)|^2\dd\Pi_\lambda .
\]
Indeed, the substitution in \eqref{an:upper}, $w_b\le1$ and the
Hilbert transform isometry bound the first integral by
$(k/2)\int_0^\infty b^{k-1}\|g_b\|_2^2\dd b<\infty$.
Expand the square and use \eqref{an:average-formula} and
\eqref{an:isometry}.

\subsection{The logarithmic kernel and sharpness}\label{an:sharpness}

Write $T=\Bess_\lambda$, $a=d/p$, $b=d/q$ and
$G(z)=\Gamma(z+1/2)/\Gamma(z)$. The isometry
$\mathcal U_p f(x)=e^{ax}f(e^x)$ maps $L^p(\mu_\lambda)$ onto
$L^p(\R)$. We use the convolution convention $K*g(x)=\int K(t)g(x-t)\dd t$.

\begin{lemma}\label{an:local-kernel}
For $1<p<\infty$, $\mathcal U_pT\mathcal U_p^{-1}$ on test functions
is principal value convolution with a kernel satisfying, for $t>0$,
\begin{equation}\label{eq:log-kernel}
 \kappa_p(t)=\sum_{j\ge0}A_j e^{-(b+2j)t},\qquad
 \kappa_p(-t)=-\sum_{j\ge0}B_j e^{-(a+1+2j)t},
\end{equation}
where $c_j=4^{-j}\binom{2j}{j}$ and
\begin{align*}
 A_j&=\frac2{\sqrt\pi}c_jG(j+d/2)
 =\frac2\pi\frac{G(j+d/2)}{G(j+1/2)}\ge\frac2\pi,\\
 B_j&=\frac{2j+1}{2j+d}A_j
 =\frac2\pi\frac{G(j+1)}{G(j+(d+1)/2)}\le\frac2\pi .
\end{align*}
The principal value integral of $\kappa_p$ is
\begin{equation}\label{eq:m-constant}
 m_{d,p}=\frac{\Gamma(d/(2q))\Gamma(d/(2p)+1/2)}
 {\Gamma(d/(2p))\Gamma(d/(2q)+1/2)}.
\end{equation}
\end{lemma}
\begin{proof}
By \eqref{an:hankel-riesz}, $T$ commutes with dilations. Thus
$\mathcal U_2 T\mathcal U_2^{-1}$ is a bounded translation invariant
operator on $L^2(\R)$. To find its Fourier multiplier, with exponential
$e^{-ix\xi}$, take $f(r)=e^{-r^2}$. The heat kernel
above gives $e^{-vL_\lambda}f=(1+4v)^{-d/2}e^{-r^2/(1+4v)}$.
Integrating $-\partial_r e^{-vL_\lambda}f$ against
$\dd v/\sqrt{\pi v}$ and setting $u=4v$ gives
\[
 Tf(r)=\frac r{\sqrt\pi}\int_0^\infty
 u^{-1/2}(1+u)^{-d/2-1}e^{-r^2/(1+u)}\dd u.
\]
The truncated integrals converge in $L^2$ by
\eqref{an:isometry} and spectral calculus, and pointwise by positivity. For $0<\operatorname{Re}z<d$, absolute
convergence and the beta integral give
\begin{equation}\label{eq:mellin-coefficient}
 \int_0^\infty Tf(r)r^{z-1}\dd r
 =\frac{\Gamma(z/2)}2 M_d(z),\qquad
 M_d(z)=\frac{G(z/2)}{G((d-z)/2)} .
\end{equation}
The Mellin transform of $f$ is $\Gamma(z/2)/2\ne0$. Thus the
multiplier at $\xi$ is $M_d(d/2-i\xi)$.

To invert it, use $G(x)G(x+1/2)=x$ and two beta integrals to write
\[
 M_d(z)=\frac{2z}{\pi}\int_0^\infty\!\int_0^\infty
 \frac{e^{-(z+1)u-(d-z)v}}{\sqrt{(1-e^{-2u})(1-e^{-2v})}}\dd u\dd v
 =z\int_\R e^{zt}L(t)\dd t ,
\]
where $t=v-u$. Expanding $(1-e^{-2\max(u,v)})^{-1/2}$ by the
binomial series and integrating in $\min(u,v)$ gives, for $t>0$,
\[
 L(t)=e^{-dt}\sum_{j\ge0}\frac{A_j e^{-2jt}}{d+2j},\qquad
 L(-t)=e^{-t}\sum_{j\ge0}\frac{A_j e^{-2jt}}{d+2j}.
\]
Indeed the coefficient is
$c_j\mathrm B(j+(d+1)/2,1/2)/\pi=A_j/(d+2j)$.
Monotonicity of $G$ gives the stated inequalities. By Stirling's
formula, as $j\to\infty$,
\[
 A_j=\frac2\pi+\frac{d-1}{2\pi j}+O_d(j^{-2}),\qquad
 B_j=\frac2\pi-\frac{d-1}{2\pi j}+O_d(j^{-2}).
\]
Since $L(\pm t)=O_d(1+|\log t|)$ and
$L(t)-L(-t)=O_d(t(1+|\log t|))$ at zero, integration by parts
on $|t|>\varepsilon$ gives
\[
 M_d(a-i\xi)=\pv\int_\R e^{-i\xi t}\kappa_p(t)\dd t,\qquad
 \kappa_p(t)=-e^{at}L'(t)\quad(t\ne0).
\]
The boundary terms at $\pm\varepsilon$ cancel in the limit.
Differentiation gives \eqref{eq:log-kernel}. This identifies the
convolution for $p=2$. For other $p$, conjugate by multiplication by
$e^{(a-d/2)x}$ on compactly supported test functions, using
$\kappa_p(t)=e^{(a-d/2)t}\kappa_2(t)$. At $\xi=0$ the mass is
$M_d(a)=m_{d,p}$.
\end{proof}

Summing the constant terms by the geometric series and using
$\sum_{j\ge1}e^{-2j|t|}/j=-\log(1-e^{-2|t|})$ gives
\begin{equation}\label{an:local-expansion}
 \kappa_p(t)=\frac1{\pi t}+\frac{d-1}{2\pi}\log\frac1{|t|}
 +O_d(1)\qquad(t\to0).
\end{equation}
The logarithmic term has the same sign on the two half-lines.
Thus $\kappa_p$ differs from $e^{-|t|}/(\pi t)$ by an $L^1$ function.
For any $s>0$ convolution by $h_s(t)=e^{-s|t|}/(\pi t)$ has norm
at most $C_p$, since $e^{-s|t|}$ is the Fourier transform of the
probability density $s/(\pi(s^2+u^2))$ and we may average modulation
conjugates of $\HH$. Hence $T$ extends boundedly to every $L^p$.

For a real-valued function $g\in C_0^\infty(\R)$ set $g_\varepsilon(x)=g(x/\varepsilon)$
and $f_\varepsilon=\mathcal U_p^{-1}g_\varepsilon$. Then
$\|f_\varepsilon\|_p^p=\varepsilon\|g\|_p^p$ and
\[
 (\kappa_p*g_\varepsilon)(\varepsilon x)
 =\HH g(x)+O_{g,d,x}(\varepsilon(1+|\log\varepsilon|)).
\]
Consequently, by Fatou's lemma,
\[
 \|\HH g\|_p^p\le\liminf_{\varepsilon\downarrow0}
 \frac{\|T f_\varepsilon\|_p^p}{\varepsilon}
 \le\|T\|_{p\to p}^p\|g\|_p^p .
\]
Density and Pichorides' theorem give the lower bound $C_p$ for every
$p$. This completes the proof of Theorem~\ref{an:main}.

\subsection{Radial functions and the vector of Riesz transforms}
\label{an:radial-section}

\begin{corollary}\label{an:radial}
For radial $F\in L^p(\R^n)$, $n\ge2$, and $p=2$ or $p\ge3$,
\[
 \norm{\,|\mathbf RF|\,}_{L^p(\R^n)}\le C_p\norm F_{L^p(\R^n)}.
\]
The constant is sharp even for real-valued radial functions
in $C_0^\infty(\R^n)$.
\end{corollary}
\begin{proof}
On radial functions $-\Delta$ is the natural Bessel operator with
$\lambda=(n-1)/2$. Spectral calculus and the radial gradient give
\eqref{intro:radial}, first with spectral cutoffs and then by
\eqref{an:isometry} and density. Apply polar integration and use the
profiles $f_\varepsilon$ above for sharpness.
\end{proof}

Two families of radial weights also preserve the sharp constant.

\begin{corollary}\label{w:radial}
Let $p\ge3$ and let $w=w_c$ with $c\ge0$, or $w(r)=r^\beta$
with $0\le\beta\le p-2$. For $\lambda>0$,
\[
 \|\Bess_\lambda\|_{L^p(w\,\dd\mu_\lambda)\to L^p(w\,\dd\mu_\lambda)}
 =C_p.
\]
The same sharp bound holds for the Riesz vector on radial functions
in $L^p(\R^n,w(|x|)\dd x)$, $n\ge2$.
\end{corollary}
\begin{proof}
Inserting $w(r)$ in \eqref{an:upper} replaces $w_b(s)$ by
$w_b(s)w(\sqrt{s^2+b^2})$. For $w=w_c$ this is
$w_{\sqrt{b^2+c^2}}(s)$, so Theorem~\ref{an:weighted} applies.

For the power weights put $Jg(s)=s^{-1}g(-1/s)$.
Substitution in the principal value integral, first for test functions
supported away from zero, gives
\[
 \HH Jg=J\HH g,\qquad
 \|Jg\|_p^p=\int_\R |g(s)|^p|s|^{p-2}\dd s .
\]
Consequently Pichorides' theorem and translation give the bound
$C_p$ for $\HH$ with weight $|s-a|^{p-2}$ for every real $a$.
Interpolation with change of measures~\cite{SW} between $a=0$
and arbitrary $a$ gives the same bound for $|s|\,|s-a|^{p-3}$.
The extensions agree on test functions supported away from $0$ and $a$,
a common dense class.

For $w(r)=r^{p-2}$ the weight on a line is $|s|(s^2+b^2)^{(p-3)/2}$.
At $p=3$ this is simply $|s|$. For $p>3$ write it as
\[
 \frac{\displaystyle\int_0^{2\pi}
 |s|\,|s\cos\theta+b\sin\theta|^{p-3}\dd\theta}
 {\displaystyle\int_0^{2\pi}|\cos\theta|^{p-3}\dd\theta}.
\]
For almost every $\theta$ the integrand is a constant multiple of
the product just considered. Averaging the $p$th power inequalities
and applying \eqref{an:upper} proves the bound for $r^{p-2}$.
Interpolation with the unweighted bound gives the remaining powers.
For complex-valued functions use Remark~\ref{an:complex}.

In the localization argument of Subsection~\ref{an:sharpness},
continuity of $w$ at one gives the same factor $w(1)>0$ on both
sides of the limiting inequality for $\HH$. This proves sharpness.
The radial assertion follows by polar integration and \eqref{intro:radial}.
\end{proof}

\section{Bounds below three}\label{sec:remaining}

\subsection{The symmetric part of the Bessel conjugate operator}

Let $T^*$ be the $L^2(\mu_\lambda)$ adjoint of $T=\Bess_\lambda$.
By duality, $\|T^*\|_{p\to p}=C_p$ for $1<p\le3/2$.
The power $f_p(r)=r^{-d/p}$ satisfies $|f_p|^p\dd\mu_\lambda=\dd r/r$
and $\mathcal U_p f_p=1$. The logarithmic kernels of $T$ and $T^*$
are $\kappa_p(t)$ and $\kappa_q(-t)$, respectively. Thus
Lemma~\ref{an:local-kernel} gives, in the principal value sense,
\[
 Tf_p=m_{d,p}f_p,\qquad T^*f_p=m_{d,q}f_p=m_{d,p}^{-1}f_p.
\]
Although $f_p\notin L^p(\mu_\lambda)$, the sum of these two
coefficients gives the exact norm of $T+T^*$.

\begin{proposition}\label{prop:symmetric-norm}
The operator $S=T+T^*$ has a nonnegative, locally integrable
kernel and extends boundedly to every $L^p(\mu_\lambda)$,
$1<p<\infty$. With $m_{d,p}$ as in \eqref{eq:m-constant},
\begin{equation}\label{eq:symmetric-norm}
 \|S\|_{p\to p}=m_{d,p}+m_{d,p}^{-1}
 \le C_p+C_p^{-1}.
\end{equation}
For $d>1$ the inequality is strict unless $p=2$.
\end{proposition}

\begin{proof}
The sum $\kappa_p(t)+\kappa_q(-t)$ is locally integrable by
\eqref{an:local-expansion} and nonnegative by \eqref{eq:log-kernel},
since $A_j\ge B_j$. Its integral is $m_{d,p}+m_{d,q}$.
Young's inequality gives the upper bound and testing on
$\mathbf1_{[-R,R]}$ as $R\to\infty$ gives equality.

For the uniform bound, set
\[
 G(x)=\frac{\Gamma(x+1/2)}{\Gamma(x)},\qquad
 h(x)=x\frac{G'(x)}{G(x)}
 =\int_0^\infty\frac{e^{-u}}{1+e^{-u/(2x)}}\dd u.
\]
The digamma integral gives the displayed identity. It shows that
$G$ is increasing and $h$ is strictly decreasing. If $1<p<2$, then
\[
 m_{d,p}=\frac{G(d/(2p))}{G(d/(2q))}>1,\qquad
 \frac{\dd}{\dd d}\log m_{d,p}
 =\frac{h(d/(2p))-h(d/(2q))}{d}<0.
\]
The reflection formula gives
$m_{1,p}=\tan(\pi/(2p))=C_p$. Hence $1<m_{d,p}<C_p$ for
$d>1$, and $x+x^{-1}$ is increasing on $[1,\infty)$.
For $p>2$ use $m_{d,p}=m_{d,q}^{-1}$ and $C_p=C_q$.
At $p=2$, $m_{d,2}=1$.
\end{proof}

\begin{remark}\label{rem:complex-riesz}
For $p\ge2$ put
\[
 D(p)=\frac{\Gamma(1/p)\Gamma(1/q+1/2)}
 {\Gamma(1/q)\Gamma(1/p+1/2)}=m_{2,q}=m_{2,p}^{-1}.
\]
For the first power of the complex Riesz transform,
\cite[Conjecture~1.5]{CDK} predicts the norm $D(p^*)$ on
$L^p(\R^2,\C)$. Interchanging coordinates identifies the norms of
$R_2+iR_1$ and $R_1+iR_2$. Proposition~\ref{prop:symmetric-norm}
gives $\|\Bess_{1/2}+\Bess_{1/2}^*\|_{p\to p}=D(p^*)+D(p^*)^{-1}$.

As observed in \cite[(5.50)]{CotlarMartingales}, $D(p)/C_p\to\pi/4$
as $p\to\infty$. In fact for $p\ne2$ and $s=\min\{p,q\}$, strict
monotonicity in $d$ gives
\[
 D(p^*)=m_{2,s}<m_{1,s}=C_p
 \le\|R_1+iR_2\|_{L^p(\R^2,\C)\to L^p(\R^2,\C)}.
\]
For real-valued functions use $|(R_1+iR_2)f|\ge|R_1f|$ for the last
inequality. Thus the conjectured formula for the first power fails
for every $p\ne2$. See also \cite[(5.6)]{CotlarMartingales}.
\end{remark}

\subsection{The estimate near one}\label{sec:proof-remaining}

For $1<p\le2$, $a=d/p\ge b=d/q$. By \eqref{eq:log-kernel}, for $t>0$,
\[
 \kappa_p(t)\ge\frac{2e^{-bt}}{\pi(1-e^{-2t})}\ge\frac{e^{-at}}{\pi t},
 \qquad |\kappa_p(-t)|\le\frac{e^{-at}}{\pi\sinh t}\le\frac{e^{-at}}{\pi t}.
\]
Thus $\kappa_p-h_a$ is nonnegative with integral $m_{d,p}$, giving
\begin{equation}\label{eq:parameter-lowp}
 \|T\|_{p\to p}\le C_p+m_{d,p}.
\end{equation}

To obtain the sharp asymptotic we must also account for the slowly
decaying terms on $t>0$. Suppose $1<p\le8/7$. Besides $h_s$ we use
\[
 H_s(t)=\frac{s e^{st/p}}{\pi\sinh(st)},\qquad s>0 .
\]
Pairing the half-lines and putting $r=e^x$ identifies $H_1$ with
the logarithmic kernel of the Hilbert transform on even functions.
Thus each dilation has norm at most $C_p$. The beta integrals in
Lemma~\ref{an:local-kernel} also hold for $d=1$, when $A_j=B_j=2/\pi$.
Hence the principal value integral of $H_s$ is $m_{1,p}=C_p$.

Put $J=\lceil d/6\rceil$. For $0\le j<J$ let
\[
 s_j=d+2qj,\quad w_j=\frac{\pi A_j}{2d},\quad
 \alpha_j=\frac{\pi A_j}{2s_j},\quad \alpha=\sum_{j<J}\alpha_j.
\]
Then $\alpha\le\sum_{j<J}w_j\le1$. Indeed, if $J=1$ this sum is
$\sqrt\pi/(2G((d+1)/2))\le1$. Otherwise $d>6$, $J\le d/3$ and
$G(x)\le\sqrt x$ by log convexity of $\Gamma$. Using
$\sum_{j<J}c_j=2G(J)/\sqrt\pi$ by induction gives
$\sum_{j<J}w_j\le2\sqrt{(2d/3)J}/d<1$.
Set $L=b+2J$ and
\[
 P=\sum_{j<J}\alpha_j H_{s_j}+(1-\alpha)h_L,\qquad E=\kappa_p-P .
\]
The singularities cancel, so $E\in L^1(\R)$. For $t>0$ the leading
term of $\alpha_j H_{s_j}$ is precisely $A_j e^{-(b+2j)t}$. Moreover,
\[
 H_{s_j}(t)-\frac{2s_j}\pi e^{-s_jt/q}
 =\frac{s_j e^{-(s_j/q+s_j)t}}{\pi\sinh(s_jt)}
 \le\frac{e^{-(b+2J-1)t}}{\pi\sinh t}
 \le\sum_{\ell\ge J}A_\ell e^{-(b+2\ell)t}.
\]
Here $s_j\ge d\ge2J-1$ and $u/\sinh u$ decreases on $(0,\infty)$.
The last sum also dominates $h_L(t)$, so $E(t)\ge0$ for $t>0$.

Write $E_-=\max\{-E,0\}$. Since
$|H_s(-t)|\ge e^{-(1+1/p)st}/(\pi t)$ for $t>0$, comparison with
$e^{-at}/(\pi t)$ and integration give
\[
 \pi\|E_-\|_1\le
 \sum_{j<J}\alpha_j\log\frac{(p+1)s_j}{d}
 +(1-\alpha)\log^+\frac{pL}{d}<0.89 .
\]
Indeed $\int_0^\infty(e^{-at}-e^{-ut})_+\dd t/t=\log^+(u/a)$.
For $J=1$ the bound is at most $\log(17/7)$, since $s_0=d$ and
$pL/d\le3p-1$. For $J\ge2$, $L\le d/8+2d/3<a$.
Since $\alpha_j=w_j d/s_j$ and $(\log y)/y\le1/e$, the sum is at most
$(p+1)\sum_{j<J}w_j/e$.

Finally the beta integral for $1/G(b/2)$ and $G(a/2)\le G(d/2)$ give
\[
 m_{d,p}\le\frac{2G(d/2)}{\sqrt\pi}\sum_{j\ge0}\frac{c_j}{b+2j}
 \le\frac{2q}\pi\alpha+R,\qquad
 R=\frac{G(d/2)}{\sqrt\pi}\sum_{j\ge J}\frac{c_j}{j}.
\]
If $J=1$, integrating the binomial series gives $\sum_{j\ge1}c_j/j
=2\log2$, so $R\le 2G(3)\log2/\sqrt\pi=15\log2/8$.
Otherwise $c_j=G(j)/(\sqrt\pi j)\le1/\sqrt{\pi j}$ for $j\ge1$.
The midpoint bound for $x^{-3/2}$ gives
$R\le\sqrt{2d}/(\pi\sqrt{J-1/2})\le4/\pi$. Hence $R<1.30$.
Now $\|E\|_1=m_{d,p}-\alpha C_p+2\|E_-\|_1$. Since $P$ is a convex
combination of kernels of norm at most $C_p$ and $C_p\le2q/\pi$,
\[
 \|T\|_{p\to p}\le C_p+\|E\|_1
 \le\frac{2q}\pi+1.30+\frac{1.78}\pi
 <7+\frac{2(q-8)}\pi .
\]
This is less than $C_p+2$, since $2q/\pi-C_p$ decreases for $q\ge8$
and $\cot(\pi/16)>5$.
Interpolating the bound $7$ at $8/7$ with the isometry at two gives
the second line of \eqref{eq:remaining}. The first line and localization
prove \eqref{eq:sharp-limit}.

\subsection{Weighted rotations below three}\label{sec:weighted-rotations}

Returning to the notation of \eqref{an:average-formula}, we claim
that for $2<p<3$ and even $g\in C_0^\infty(\R)$,
\begin{equation}\label{eq:tilted}
 \|\HH g\|_{L^p(w_b^{p-2}\dd s)}
 \le C_p\|g\|_{L^p(w_b^{p-2}\dd s)}.
\end{equation}
For odd functions the estimate follows by interpolation~\cite{SW}
between the unweighted inequality and the one for $w_b$ proved
in Proposition~\ref{prop:slice-sharp}. Apply interpolation to $\HH$ composed
with the odd projection, contractive for both measures. For $b=0$
use Pichorides' theorem. For $b>0$ inversion sends an even $g$ to the
odd function $Jg(s)=s^{-1}g(-1/s)$. We have $\HH J=J\HH$ and
\[
 \int_\R |Jg|^p w_{1/b}^{p-2}\dd s
 =b^{p-2}\int_\R |g|^p w_b^{p-2}\dd s.
\]
This proves \eqref{eq:tilted} by inversion, first for test functions supported
away from zero and then by density. Here we used the inversion
identity from the proof of Corollary~\ref{w:radial}.

Let $M_j=\int t^j\dd\sigma(t)$ for the probability measure $\sigma$
on $(0,1)$ proportional to $(1-t^2)^{(d-3)/2}\dd t$.
Putting $t=\sqrt{1-b^2/r^2}$ in \eqref{an:average-formula} gives
$\dd\nu=t\dd\sigma/M_1$ as the averaging measure.
Apply H\"older's inequality in this average with $\rho=t^{p-3}$,
\[
 \left|\int \HH g_b(rt)\dd\nu\right|^p
 \le\left(\int\rho^{-1/(p-1)}\dd\nu\right)^{p-1}
 \int|\HH g_b(rt)|^p\rho\dd\nu .
\]
Integrating as in \eqref{an:upper}, at fixed $b$ we have $s=rt$,
$t=w_b(s)$ and $\rho\dd r=w_b^{p-2}\dd s$. Apply \eqref{eq:tilted}
and reverse the substitutions. Since $\int\rho\dd\nu=M_{p-2}/M_1$
and $\int\rho^{-1/(p-1)}\dd\nu=M_{2/(p-1)}/M_1$, we obtain
\[
 \|T\|_{p\to p}\le C_p\frac{M_{p-2}^{1/p}M_{2/(p-1)}^{1/q}}{M_1}
 \le \mathcal A(p).
\]
To see the last inequality, take a standard Gaussian $Z$. The beta
integral gives $\mathbb E|Z|^j=M_j L_j$, where
$L_j=2^{j/2}\Gamma((d+j)/2)/\Gamma(d/2)$. Since
$(p-2)/p+2/((p-1)q)=1$, log convexity gives
$L_1\le L_{p-2}^{1/p}L_{2/(p-1)}^{1/q}$. Replacing the moments by
Gaussian moments therefore gives the bound $\mathcal A(p)$.

Interpolation with the isometry at two proves the last line of
\eqref{eq:remaining}. For $1<p<2$, taking $\rho=t^{-1}$ and using
the unweighted Hilbert transform gives $\|T\|_{p\to p}\le C_p M_q^{1/q}/M_1$.
For $d=3$, $\sigma$ is uniform, so $\|\Bess_1\|_{3/2\to3/2}\le 2^{1/3}\sqrt3$.

\subsection[Proof of Corollary~\ref*{cor:below-three}]
  {Proof of Corollary~\ref{cor:below-three}}
To find the best choice of $s$ in \eqref{eq:remaining}, put
$F(s)=s\log\mathcal A(s)$ and $\Phi(s)=(s-2)F'(s)-F(s)$.
Writing $u=s-1$ and $\psi=(\log\Gamma)'$, we have
\[
 F''(s)=\frac{\pi^2\cos(\pi/s)}{s^3\sin^2(\pi/s)}
 +\frac14\psi'(u/2)+\frac1{u^3}\psi'(1/2+1/u)>0.
\]
Thus $\Phi'(s)=(s-2)F''(s)>0$ for $2<s<3$. Since
$\Phi(2+)=-\log(\pi/2)<0$ and $\Phi(3)=2\pi/(3\sqrt3)-\log3>0$,
$\Phi$ has a unique zero $s_0$. The derivative of $F(s)/(s-2)$
has the sign of $\Phi(s)$, so the minimum in \eqref{eq:remaining}
occurs at $s=\max\{p,s_0\}$. Numerically $s_0\simeq2.868$.

For an elementary bound we use the nearby exponent $r=23/8$.
We claim that
\begin{equation}\label{eq:explicit-A}
 \log\frac{\mathcal A(s)}{C_s}\le
 \frac{\pi^2(3-s)^2}{12(s-1)^3}\le\frac{(3-s)^2}{8},
 \qquad r\le s\le3.
\end{equation}
Put $x=(3-s)/2$. Then
$s\log(\mathcal A(s)/C_s)=\log\Gamma(1-x)+u\log\Gamma(1+x/u)$.
The linear terms in Taylor's formula at one cancel. For $v\ge1-x$,
\[
 (\log\Gamma)''(v)=\sum_{j\ge0}(j+v)^{-2}
 \le\frac{\pi^2}{6(1-x)^2}.
\]
This gives \eqref{eq:explicit-A} since $1-x=u/2$. In fact
$\mathcal A(s)/C_s=1+\pi^2(3-s)^2/96+O((3-s)^3)$ as $s\uparrow3$.

At $s=r$, $\tan(\pi/138)\ge\pi/138$ gives
\[
 C_r=\cot(\pi/6+\pi/138)\le\frac{\sqrt3-\pi/138}{1+\sqrt3\pi/138}
 <1.64445 .
\]
Thus $(C_r e^{1/512})^{23/7}<5.16$, using $e^{1/512}<512/511$.
Taking $s=\max\{p,r\}$ in \eqref{eq:remaining} proves the two bounds.

Since $5.16<3^{3/2}$, the first bound improves interpolation at three.
For the second, $p\log C_p+p(3-p)^2/8$ is convex on $[r,3]$.
Indeed, its second derivative is the first term in the formula for
$F''(p)$ plus $3(p-2)/4$. It lies below $\tfrac32(p-2)\log3$ at $r$
and agrees with it at three.

For $r<p<3$ we have $e^{(3-p)^2/8}\le e^{1/512}<1.009$.
For $2<p\le r$ put $y=\pi(1-2/p)/2$ and
$c=2\log(5.16)/\pi-1<0.0448$. Since $\sec t\ge1+t^2/2$ on
$[0,y]$, we have $\log C_p=\int_0^y\sec t\dd t\ge y+y^3/6$.
Maximizing the resulting cubic gives
\[
 \log\frac{(5.16)^{1-2/p}}{C_p}
 \le cy-\frac{y^3}{6}
 \le\frac{2\sqrt2}{3}c^{3/2}
 <0.00895<\log(1.009).
\]

\section{Martingale inequalities}\label{sec:mart}

\subsection{The martingale Cotlar identity}

We outline a probabilistic proof of Theorem~\ref{an:weighted}.
The essential point is that part of the terminal value of the
martingale can be omitted. This corresponds to discarding the
interval $(-b,b)$ in Subsection~\ref{sec:proof-weighted}.

Let $Z=X+iY$ be a bounded continuous conformal martingale starting
at zero. Thus $[X]=[Y]$ and $[X,Y]=0$. Let $\tau$ be an almost surely
finite stopping time and $E\in\mathcal F_\tau$ an event on which
$Y_\tau=0$. We claim that
\begin{equation}\label{mart:discard}
 \|Y_\tau\|_p\le C_p\|X_\tau\mathbf1_{E^c}\|_p,\qquad p\ge3 .
\end{equation}

First let $p=2r\ge4$. By It\^o's formula $\dd(Z^2)=2Z\dd Z$, so
$Z^2=U+iV$ is again conformal. Suppressing the terminal subscripts,
the martingale Cotlar identity \cite[Lemma~4.7 and (4.9)]{CotlarMartingales}
gives
\[
 Y^2=(X^2-U)\mathbf1_{E^c},\qquad V=2XY\mathbf1_{E^c}.
\]
Put $u=\|X\mathbf1_{E^c}\|_p$ and $v=\|Y\|_p$. Applying the ordinary
conformal martingale inequality of Ba\~nuelos and Wang~\cite{BW}
to $iZ^2$ and then H\"older's inequality, we obtain
\[
 v^2\le u^2+\|U\|_r\le u^2+C_r\|V\|_r\le u^2+2C_r uv .
\]
Thus $v\le(C_r+\sqrt{1+C_r^2})u=C_p u$. For $p=4$ only the
$L^2$ isometry is needed. Taking $E=\varnothing$ at the preceding
steps gives \eqref{mart:discard} for $p=4,8,16,\ldots$ by induction.

For the full range $p\ge3$, use $U_p$ from Proposition~\ref{an:majorant}.
For smooth $U$ the drift of $U(Z)$ is
$\tfrac12\Delta U(Z)\dd[X]$. Regularize $U_p$ by convolution and
stop also at time $m$ and when $[X]$ reaches $m$. By It\^o's formula,
local uniform convergence and then bounded convergence as $m\to\infty$,
\[
 0=U_p(0)\ge\mathbb E U_p(Z_\tau)
 \ge\mathbb E|Y_\tau|^p-C_p^p\mathbb E\bigl(|X_\tau|^p\mathbf1_{E^c}\bigr).
\]
The last inequality uses $U_p\ge0$ on the real axis.

To recover \eqref{an:weighted-H-bound}, start planar Brownian motion $B$
at $ih$ and stop it at its first hit $\tau$ of $\R$. With $F,G_b$ as
in Subsection~\ref{sec:proof-weighted}, take
\[
 Z_t=G_b(B_{t\wedge\tau})-c_h,\qquad
 c_h=G_b(ih)=F(i\sqrt{h^2+b^2})\in\R,\qquad E=\{|B_\tau|\le b\}.
\]
Holomorphy gives conformality and $Y_\tau=0$ on $E$. The exit law
has density $h/(\pi(h^2+v^2))$ on $\R$ (see \cite{RevuzYor}).
Multiplying this law by $\pi h$ gives $\dd m_h=h^2(h^2+v^2)^{-1}\dd v$.
Since $c_h=O(h^{-1})$, its $L^p(m_h)$ norm is $O(h^{1/p-1})$.
Letting $h\to\infty$ in \eqref{mart:discard} therefore gives
\[
 \int_\R|\operatorname{Im}G_b(v)|^p\dd v
 \le C_p^p\int_{|v|>b}|\operatorname{Re}G_b(v)|^p\dd v .
\]
The substitution $s=\sgn(v)\sqrt{v^2-b^2}$ proves
\eqref{an:weighted-H-bound}, and \eqref{an:upper} gives the Bessel
inequality.

In fact, for any $b>0$ the best constant in the martingale inequality
with $X_\tau\mathbf1_{E^c}$ is exactly $W_{p,b}$ of
Proposition~\ref{prop:slice-sharp}. The exit argument gives the lower
bound for every $p>1$. For $2<p<3$ the superharmonic function in the
proof of that proposition gives the upper bound $\tan(\pi/p)$ by
the same argument.

\subsection{The constants of Davis and Os\k{e}kowski}\label{sec:davis}

We now take $E=\varnothing$ and allow both martingales to take
values in a Hilbert space. The sharp constants in this case are
closely related to those in the inequalities of Davis for Brownian
motion. Let $z_p$ be the largest positive zero of the parabolic
cylinder function $D_p$, normalized by
$D_p(x)\sim x^p e^{-x^2/4}$ as $x\to\infty$. For a standard
one-dimensional Brownian motion $B$ starting at zero and stopping
times $\tau$ with $\sqrt\tau\in L^p$, Davis~\cite{Davis} proved the
sharp inequalities
\[
 \|\sqrt\tau\|_p\le z_p^{-1}\|B_\tau\|_p\quad(1<p\le2),\qquad
 \|B_\tau\|_p\le z_p\|\sqrt\tau\|_p\quad(p\ge2).
\]

Let $X,Y$ be Hilbert-space-valued martingales with
$[X^i,Y^j]=0$ for all coordinates $i,j$ and $Y$ differentially
subordinate to $X$, that is, $[X]-[Y]$ is nonnegative and
nondecreasing. Here $[X]=\sum_i[X^i]$. With $\|X\|_p=\sup_t\|X_t\|_p$,
Os\k{e}kowski~\cite[Theorem~1.4]{Osekowski} proved that
\begin{equation}\label{mart:ose}
 \|Y\|_p\le\mathfrak C_p\|X\|_p,\qquad
 \mathfrak C_p=
 \begin{cases}
 z_p^{-1},&1<p\le2,\\
 z_p,&2<p<3,\\
 C_p,&3\le p<\infty,
 \end{cases}
\end{equation}
and the constants are sharp. If $Y$ is real-valued for $p\le2$,
or $X$ is real-valued for $p\ge2$, the sharp constant is $C_p$
\cite{BW}, \cite[Theorem~1.2]{Osekowski}.

To see how the constants of Davis enter, let $W$ be an independent
$n$-dimensional Brownian motion and let $\tau$ depend only on $B$.
The martingales $B$ and $W/\sqrt n$ stopped at $\tau$ are orthogonal
and have the same quadratic variation. Conditioning on $\tau$ gives
\[
 \|W_\tau/\sqrt n\|_p
 =\bigl(\mathbb E|W_1/\sqrt n|^p\bigr)^{1/p}\|\sqrt\tau\|_p
 \longrightarrow \|\sqrt\tau\|_p .
\]
Taking $X$ to be the stopped $B$ for $1<p<2$ and reversing the roles
for $2<p<3$ gives the corresponding lower bounds in \eqref{mart:ose}.

For $n=1$ the Gaussian factor in the last display is
$\gamma_p=(\mathbb E|G|^p)^{1/p}$, where $G$ is a standard normal
random variable. We have
\begin{equation}\label{mart:gap}
 \frac{\gamma_p}{z_p}<C_p<\frac1{z_p}\quad(1<p<2),\qquad
 C_p<z_p\quad(2<p<3).
\end{equation}
Indeed, for $x>0$ put $h_p(x)=\mathbb E\operatorname{Re}((x+iG)^p)$,
using the principal branch. Gaussian integration by parts gives
$h_p''-xh_p'+ph_p=0$. Since $h_p(x)\sim x^p$ at infinity,
$h_p(x)=e^{x^2/4}D_p(x)$. For $a\in\{p,2\}$, put $r=t^{1/a}$,
$w=x+ir$ and $F_a(t)=\operatorname{Re}(w^p)$. Then
\[
 \frac{a^2}{p}r^{2a-1}F_a''(t)
 =(a-1)x\operatorname{Im}(w^{p-2})+(a-p)r\operatorname{Re}(w^{p-2}).
\]
For $1<p<2$ this is negative when $a=p$ and positive when $a=2$.
For $2<p<3$ it is negative when $a=2$. Both assertions for $a=2$
follow from $\tan(|p-2|\theta)<|p-2|\tan\theta$, where $\theta=\arg w$.

For $1<p<2$, strict Jensen's inequality applied to $|G|^a$ at $x=z_p$
gives
\[
 \operatorname{Re}((z_p+i)^p)<h_p(z_p)=0
 <\operatorname{Re}((z_p+i\gamma_p)^p).
\]
Comparing the arguments of $z_p+i$ and $z_p+i\gamma_p$ with
$\pi/(2p)$ gives the first two inequalities in \eqref{mart:gap}.
For $2<p<3$, Jensen's inequality at $x=C_p$ gives
$h_p(C_p)<\operatorname{Re}((C_p+i)^p)=0$. Since $h_p$ is positive
for large $x$, we have $z_p>C_p$.

\subsection{Comparison with the Bessel norm}

The coincidence of the constants for $p\ge3$ suggests comparing
$\mathfrak C_p$ with the Bessel norm below three. Put
$N_p=\sup_{\lambda>0}\|\Bess_\lambda\|_{p\to p}$.

\begin{proposition}\label{mart:comparison}
We have
\[
 \lim_{p\downarrow1}\frac{N_p}{\mathfrak C_p}=\sqrt{\frac2\pi}.
\]
Moreover, $N_p<z_p$ for $p>2$ sufficiently close to two and
for $p<3$ sufficiently close to three.
\end{proposition}
\begin{proof}
Set $z_1=0$. At $p=1,2,3$ the largest real zeros of $D_p$ are
$0,1,\sqrt3$, respectively. They are simple. The implicit function
theorem and the locally uniform asymptotic formula for $D_p$ at
infinity show that each continues to be the largest real zero
for nearby $p$.
Writing a dot for differentiation in $p$, the equation
$D_p''+(p+\tfrac12-x^2/4)D_p=0$ gives
\[
 (D_p\dot D_p'-D_p'\dot D_p)'=-D_p^2,\qquad
 \frac{\dd z_p}{\dd p}
 =\frac{\displaystyle\int_{z_p}^\infty D_p(x)^2\dd x}
        {D_p'(z_p)^2}.
\]
Indeed, integrate the first identity from $z_p$ to infinity and
differentiate $D_p(z_p)=0$. The dependence on $p$ and decay at
infinity follow from \cite[Sections~12.2 and 12.9]{DLMF}.

Put $M(a)=e^{a^2/2}\int_a^\infty e^{-x^2/2}\dd x$. Substituting
$e^{x^2/4}D_j(x)=x,x^2-1,x^3-3x$ for $j=1,2,3$, respectively,
and integrating by parts gives
\[
 z'_1=\sqrt{\pi/2},\qquad
 z'_2=\frac{1+M(1)}2,\qquad
 z'_3=\frac1{\sqrt3}+\frac{M(\sqrt3)}6 .
\]
The first formula and \eqref{eq:sharp-limit} give the stated limit.

Put $I_j=\int_0^\infty t^j e^{-t-t^2/2}\dd t$. Integration by parts
gives $I_0=M(1)$, $I_1=1-I_0$ and $I_{j+1}=jI_{j-1}-I_j$ for $j\ge1$.
In particular,
\[
 I_8=764M(1)-492>0 .
\]
Thus $z'_2>\tfrac12\log(5.16)$, the derivative at two of the first
bound in Corollary~\ref{cor:below-three}. At three, $M(a)<1/a$ for
$a>0$ gives
\[
 z'_3<\frac7{6\sqrt3}<\frac{2\pi}9=C'_3 .
\]
The second bound in Corollary~\ref{cor:below-three} has derivative
$C'_3$ at three. Both bounds agree with $z_p$ at the respective
endpoints, which proves the two strict inequalities.
\end{proof}

Thus the sharp martingale constant is strictly larger than the
Bessel norm in each of these ranges, uniformly in $\lambda$.
The question of equality with $C_p$ remains open there.

\ifemsstyle\else\clearpage\fi
\section{Weighted inequalities for Riesz transforms with the Pichorides constant}
\label{sec:weighted-riesz}

Fix $n\ge2$, $1\le j\le n$ and $1<p<\infty$. The Riesz transform
$R_j$ is bounded on $L^p(w\,\dd x)$ if and only if $w\in A_p(\R^n)$.
Coifman and Fefferman~\cite{CF} proved sufficiency. Stein~\cite[p.~210]{SteinHA}
proved necessity for a single Riesz transform.

For $w=1$ the norm of $R_j$ is $C_p$. Theorem~\ref{an:weighted}
suggests the following question. For which $w\in A_p(\R^n)$ do we have
\begin{equation}\label{w:question}
 \int_{\R^n}|R_j F(x)|^p w(x)\dd x
 \le C_p^p\int_{\R^n}|F(x)|^p w(x)\dd x
\end{equation}
for every real-valued function $F\in C_0^\infty(\R^n)$? 

As one might expect, membership in $A_p(\R^n)$ alone does
not guarantee \eqref{w:question}. This is already the case
for the Hilbert transform on the real line. Indeed, as we
shall see in Theorem~\ref{w:strict}, for $b>0$ and $p>2$
the norm of $\HH$ on $L^p(w_b\,\dd s)$ is strictly larger
than $C_p$, and the same is true for $R_j$ on
$L^p(W_b\,\dd x)$. What is perhaps surprising is that for
$p\ge3$ and radial functions, the Pichorides constant is
preserved even for the full vector of Riesz transforms.

Any bound valid for all $F$ with weight $w$ also holds for $w=1$,
both for $R_j$ and for $\mathbf R$. Indeed, take a Lebesgue point
$x_0$ with $0<w(x_0)<\infty$ and test on $F((x-x_0)/\varepsilon)$.
Translation and dilation invariance replace $w$ by
$w(x_0+\varepsilon x)$, which converges to $w(x_0)$ in $L^1_{\rm loc}$.
Use compact support on the right and Fatou's lemma along a subsequence
on the left. Thus whenever \eqref{w:question} holds, $C_p$ is sharp.

For $b>0$ set $W_b(x)=w_b(x_j)$. By Fubini's theorem
$[W_b]_{A_p(\R^n)}=[w_b]_{A_p(\R)}$, so $W_b\in A_p(\R^n)$ precisely
when $p>2$. Write $\|\cdot\|_{p,w}$ for the norm in $L^p(w\,\dd x)$.

\subsection{Sharp bounds for radial functions}

\begin{theorem}\label{w:radial-coordinate}
Let $n\ge2$, $1\le j\le n$, $b>0$ and $3\le p<\infty$.
For every real-valued radial function $F\in L^p(W_b\,\dd x)$ we have
\[
 \|\,|\mathbf R F|\,\|_{p,W_b}\le C_p\|F\|_{p,W_b},\qquad
 \|R_j F\|_{p,W_b}\le C_p\,a_{n,p}\|F\|_{p,W_b},
\]
where
\[
 a_{n,p}=\left(
 \frac{\Gamma(1+p/2)\Gamma((n+1)/2)}{\Gamma((n+p+1)/2)}
 \right)^{1/p}<1 .
\]
Both constants are sharp even for $F\in C_0^\infty(\R^n)$.
\end{theorem}

\begin{proof}
By density take $F(x)=f(|x|)$ with $f\in C_0^\infty(0,\infty)$.
Put $\lambda=(n-1)/2$. For $t=|\theta_j|>0$ we have by \eqref{intro:radial}
\[
 \mathbf RF(r\theta)=\theta\Bess_\lambda f(r),\qquad
 W_b(r\theta)=\frac{rt}{\sqrt{r^2t^2+b^2}}=w_{b/t}(r).
\]
Apply Corollary~\ref{w:radial} on each ray and integrate over the
sphere to obtain the first estimate. For normalized surface measure
$\sigma$ on $S^{n-1}$ we have
\[
 \frac{\int_{S^{n-1}}t^p W_b(r\theta)\dd\sigma(\theta)}
      {\int_{S^{n-1}}W_b(r\theta)\dd\sigma(\theta)}
 \le \frac{\int_{S^{n-1}}t^{p+1}\dd\sigma(\theta)}
          {\int_{S^{n-1}}t\dd\sigma(\theta)}=a_{n,p}^p .
\]
Indeed, apply Chebyshev's integral inequality with measure
$t\dd\sigma$ since $t^p$ increases and $W_b(r\theta)/t=r(b^2+r^2t^2)^{-1/2}$ decreases
with $t$. The equality follows by the beta integral since $t$ has
density proportional to $(1-t^2)^{(n-3)/2}$. Polar integration now
gives $\|R_jF\|_{p,W_b}\le a_{n,p}\|\,|\mathbf RF|\,\|_{p,W_b}$.

For sharpness apply either estimate to $F(x/\varepsilon)$ and
change variables. The same estimate holds with weight
$(b/\varepsilon)W_b(\varepsilon x)$ and hence, by monotone
convergence as $\varepsilon\downarrow0$, with $|x_j|$. The angular
ratio is now $a_{n,p}^p$ for every $r$. The radial weight is $r$,
for which Corollary~\ref{w:radial} is sharp since $1\le p-2$.
\end{proof}

For radial functions $A_p$ is no longer necessary. For example,
$w(x)=(|x_j|/|x|)^{p-1}$ lies outside $A_p$ since $w^{-1/(p-1)}$
is not locally integrable. Yet $F$ and $|\mathbf RF|$ are both radial
in Corollary~\ref{an:radial}, so inserting $w$ multiplies both integrals
by the same spherical average and preserves the sharp constant.

\subsection{Reduction to the Hilbert transform}

Write $x=se_j+y$, $y\perp e_j$. We now consider $F(se_j+y)=g(s,|y|)$.
In dimension two this means that $F$ is even in the other coordinate.

\begin{proposition}\label{w:transfer}
Let $1<p<\infty$ and let $v$ be a locally integrable weight on
$\R$, positive almost everywhere. With weight
$v(x_j)$ the norm of $R_j$ on functions of the form $g(s,|y|)$
and its norm on all functions both equal the norm of $\HH$ on
$L^p(v\,\dd s)$.
\end{proposition}

\begin{proof}
We take the best constants on real-valued $C_0^\infty$ functions,
allowing the value $+\infty$. Let $\HH_\theta$ be the Hilbert
transform in direction $\theta$. The method of rotations~\cite{CZ} gives
\[
 R_jF=\frac{\int_{S^{n-1}}\theta_j\HH_\theta F\dd\sigma(\theta)}
            {\int_{S^{n-1}}|\theta_j|\dd\sigma(\theta)} .
\]
On a line $z+u\theta$ the weight is $v(z_j+u\theta_j)$. For
$\theta_j\ne0$ an affine change of variable gives the same Hilbert
transform norm as for $v$. Fubini's theorem and Minkowski's
inequality give the upper bound for all $F$.

Conversely, take $F_\varepsilon(se_j+y)=g(s)\psi(\varepsilon y)$
with $g,\psi$ smooth, real-valued and compactly supported, and
$\psi$ radial and nonzero. The Fourier transform in $(s,y)$ of
$(R_jF_\varepsilon)(se_j+y/\varepsilon)$ is
\[
 \frac{-i\xi}{(\xi^2+\varepsilon^2|\eta|^2)^{1/2}}
 \widehat g(\xi)\widehat\psi(\eta).
\]
By Fourier inversion and dominated convergence the functions
converge pointwise to $(\HH g)(s)\psi(y)$. The change of scale in
$y$ leaves $v(s)$ unchanged. Fatou's lemma and cancellation of
$\|\psi\|_p$ give the reverse bound.
\end{proof}

Thus \eqref{w:question} holds for $w(x)=|x_j|^\beta$ with $\beta$
between $0$ and $p-2$, in either order. Use the inversion in the
proof of Corollary~\ref{w:radial} for $\HH$ with weight $|s|^{p-2}$
and interpolate with the unweighted estimate.

\subsection{Symmetry about a coordinate axis}

\begin{theorem}\label{w:strict}
Let $b>0$. For $2<p<\infty$ the norm of $R_j$ on $L^p(W_b\,\dd x)$
is finite and strictly larger than $C_p$. For $1<p\le2$ it is
infinite. Both conclusions hold even for $F(se_j+y)=g(s,|y|)$.
\end{theorem}

\begin{proof}
By Proposition~\ref{w:transfer} it suffices to consider $\HH$ on
$L^p(w_b\,\dd s)$. Boundedness is equivalent to $p>2$ by~\cite{HMW}.
Proposition~\ref{prop:slice-sharp} settles the case $2<p<3$.
Let $p\ge3$. By dilation take $b=1$. Write $w=w_1$ and set
\[
 \Psi(z)=|\operatorname{Im}z|^p-C_p^p|\operatorname{Re}z|^p,\qquad
 v(t)=\Psi(e^{it}),\qquad \theta=\frac\pi2-\alpha ,
\]
where $\alpha$ is as in \eqref{an:constants}. Lemma~\ref{an:angular}
gives $v(\theta)=v(\pi-\theta)=0$ and
$v'(\theta)=-v'(\pi-\theta)=pK_p$.
It suffices to find a function $F$ in the Hardy space $H^p(\Hh)$
with $I(F)=\int_\R w(x)\Psi(F(x))\dd x>0$, since its boundary values
satisfy $\HH(\operatorname{Re}F)=\operatorname{Im}F$.

For $a\ge1$ and $0<\varepsilon<1/p$ take the principal branches in
\[
 F_{\varepsilon,a}(z)=e^{i(\pi/2+\alpha+\pi\varepsilon/2)}
 (z-a)^{-1/p+\varepsilon}(z-a+i)^{-2\varepsilon}.
\]
The boundary modulus belongs to $L^p(\R)$ and dominates the modulus
on each horizontal line. We first show that
\begin{equation}\label{w:base}
 \lim_{\varepsilon\downarrow0}I(F_{\varepsilon,a})
 =\pi K_p(w(a)-1).
\end{equation}
For $t>0$, the arguments at $a-t$ and $a+t$ are
$\theta+\varepsilon L(t)$ and $\pi-\theta-\varepsilon L(t)$,
respectively, where $L(t)=2\arctan(1/t)-\pi/2$.
Both give the same value of $v$. Hence
\[
 I(F_{\varepsilon,a})=\int_0^\infty
 [w(a-t)+w(a+t)]v(\theta+\varepsilon L(t))\dd\mu_\varepsilon(t),
\]
where $\dd\mu_\varepsilon=t^{-1+p\varepsilon}(1+t^2)^{-p\varepsilon}\dd t$.
On $[0,\infty]$ we have
$p\varepsilon\dd\mu_\varepsilon\to\delta_0+\delta_\infty$ weakly.
Indeed, substitute $u=t^{p\varepsilon}$ on $(0,1)$ and use invariance
under $t\mapsto1/t$. Since $v(\theta+\varepsilon L)/(p\varepsilon)$
converges uniformly to $K_pL$ and $L(0+)=-L(\infty)=\pi/2$,
this proves \eqref{w:base}.

The loss in \eqref{w:base} is of order $a^{-2}$. We obtain a positive
term of order $a^{-1}$ by multiplying $F_{\varepsilon,a}$ by
$1+\delta h_a$, where
\[
 h(z)=\frac{i}{(z+i)^2},\qquad h_a(z)=\frac{a-z}{a}h(z).
\]
We have $|h_a|\le2$ on $\overline{\Hh}$. For $0<\delta\le1/4$,
uniformly in $\varphi$,
\[
 \Psi(e^{i\varphi}(1+\delta h_a))
 =v(\varphi)+\delta\bigl(pv(\varphi)\operatorname{Re}h_a
       +v'(\varphi)\operatorname{Im}h_a\bigr)+O_p(\delta^2|h_a|^2).
\]
Take $\varphi=\arg F_{\varepsilon,a}(x)$ and multiply by
$w(x)|F_{\varepsilon,a}(x)|^p$. For $x\ne a$,
$v(\varphi)\to0$, $v'(\varphi)\to pK_p\sgn(a-x)$ and
$|x-a|\,|F_{\varepsilon,a}(x)|^p\to1$.
Since $|F_{\varepsilon,a}|^p|h_a|\le |h|/a$, dominated convergence
and \eqref{w:base} give
\[
 \lim_{\varepsilon\downarrow0}I(F_{\varepsilon,a}(1+\delta h_a))
 =\pi K_p(w(a)-1)+\frac{\delta pK_p}{a}
 \int_\R w(x)\operatorname{Im}h(x)\dd x+O_p(\delta^2/a).
\]
Here the factor $a-x$ cancels both the sign and the singularity.
The integral is
\[
 2\int_0^\infty\frac{x(x^2-1)}{(1+x^2)^{5/2}}\dd x=\frac23 .
\]
Choose $\delta>0$ sufficiently small, then $a$ sufficiently large
and finally $\varepsilon$ sufficiently small. The resulting function
$F$ satisfies $I(F)>0$. Approximate $\operatorname{Re}F$ in unweighted
$L^p$ by real-valued functions in $C_0^\infty(\R)$. Since $w\le1$
and $\HH$ is bounded on $L^p(\R)$, the strict inequality persists.
\end{proof}

Theorem~\ref{an:weighted} suggests a different symmetry. For $p\ge3$
and $w=W_b$, does \eqref{w:question} hold if $F$ is even in $x_j$,
with no symmetry assumption on the remaining variables?

\section{AI Disclosure}
The mathematical approach of this paper, including its techniques, proofs, and technical calulations, originated with the authors. OpenAI's ChatGPT was used extensively for mathematical discussion and exploration, refinement of proofs, literature searches, proofreading, and manuscript preparation. The authors reviewed and revised all AI-generated contributions and take full responsibility for the mathematical content and its presentation.

\clearpage
\ifemsstyle\else
  \phantomsection
  \addcontentsline{toc}{section}{\refname}
\fi

\ifemsstyle
  % EMS inserts space above the names and 8 mm after the last address.
  \enlargethispage{8mm}
  \vspace{-1.5\baselineskip}
\fi

\end{document}